\documentclass{amsart}

\usepackage{amssymb}
\usepackage{amsmath}
\usepackage{amsthm}
\usepackage{amsfonts}

\usepackage{a4wide}

\newtheorem{fundamental}{FUNDAMENTAL THEOREM}[section]
\newtheorem{theorem}{Theorem}[section]

\theoremstyle{definition}
\newtheorem{definition}{Definition}[section]
\newtheorem{remark}{Remark}[section]

\numberwithin{equation}{section}

\begin{document}


\title
[Symmetries and phases of J. M. Hauer's \(44\) Tropen]{Symmetries and phases of J. M. Hauer's \(44\) Tropen \\ as orbits under the group of interval shifts}

\author{Helga Boyer von Berghof}
\address{Krenngasse 43\\8010 Graz\\Austria}
\email{helgaboyervonberghof@gmail.com}

\author{Daniel C. Mayer}
\address{Naglergasse 53\\8010 Graz\\Austria}
\email{quantum.algebra@icloud.com}
\urladdr{http://www.algebra.at}

\thanks{Research of the second author supported by the Austrian Science Fund (FWF): projects
P26008-N25, J0497-PHY, and by the European Union Research Executive Agency (EUREA): project Horizon Europe 2021--2027.}


\date{Tuesday, 8 December 2026}

\begin{abstract}
We establish a rigorous mathematical model
for exo-, endo-, mono- and poly-symmetry,
and phases of the \(44\) \textit{Tropen}
by \textit{Josef Matthias Hauer},
that is, unions \(H^G\cup K^G\)
of orbit pairs \((H^G,K^G)\) of
monotonically ascending twelve tone half series
\(H=(H_1,\ldots,H_6)\in\lbrace 0,\ldots,11\rbrace^6\),
and their complements \(K\),
under the additive cyclic group
\(G=\mathbb{Z}/12\,\mathbb{Z}\)
of \textit{transpositions} (interval shifts).
\end{abstract}

\maketitle


\section{Introduction}
\label{s:Intro}

\noindent
Our mathematical model for twelve tone series
is based on the notion of scale degree and pitch classes.
The \textit{scale degree} only admits
a coarse characterization of a triad,
independently of its tonic and of its mode.
The major triad \(\mathrm{XM}\) and the minor triad \(\mathrm{xm}\),
with respect to any tonic \(\mathrm{X}\), respectively \(\mathrm{x}\),
are both represented by
the triplet \(\lbrack\hat{1},\hat{3},\hat{5}\rbrack\) of scale degrees.
With sets of \textit{pitch classes}, however, we are able
to fix the tonic, for instance \(\mathrm{A}\),
and to distinguish
the major triad \(\mathrm{AM}\), \(\lbrack 0,4,7\rbrack\),
which is a symbol for \(\lbrack a,c^{\sharp},e\rbrack\),
from the minor triad \(\mathrm{am}\), \(\lbrack 0,3,7\rbrack\),
which is a symbol for \(\lbrack a,c,e\rbrack\).

\noindent
An overview of scale degrees and pitch classes is given in Table
\ref{tbl:ScaleAndPitch}
with respect to the tonic \(\mathrm{A}\).


\renewcommand{\arraystretch}{1.5}

\begin{table}[ht]
\caption{Scale degrees and pitch classes}
\label{tbl:ScaleAndPitch}
\begin{center}
\begin{tabular}{|l|c|c|c|c|c|c|c|c|c|c|c|c|}
\hline
 Scale degree & \(\hat{1}\) &                & \(\hat{2}\) & \(\hat{3}\) &                & \(\hat{4}\) &                & \(\hat{5}\) & \(\hat{6}\) &                & \(\hat{7}\) &                \\
\hline
 Sharp        &             & \(a^{\sharp}\) &             &             & \(c^{\sharp}\) &             & \(d^{\sharp}\) &             &             & \(f^{\sharp}\) &             & \(g^{\sharp}\) \\
 Tonic        & \(a\)       &                & \(b\)       & \(c\)       &                & \(d\)       &                & \(e\)       & \(f\)       &                & \(g\)       &                \\
 Flat         &             & \(b^{\flat}\)  &             &             & \(d^{\flat}\)  &             & \(e^{\flat}\)  &             &             & \(g^{\flat}\)  &             & \(a^{\flat}\)  \\ 
\hline     
 Pitch class  & \(0\)       & \(1\)          & \(2\)       & \(3\)       & \(4\)          & \(5\)       & \(6\)          & \(7\)       & \(8\)       & \(9\)          & \(10\)      & \(11\)         \\      
\hline
\end{tabular}
\end{center}
\end{table}


\noindent
As a basis for the pitch classes, we take the \textit{well tempered} scale,
which is characterized by the frequency relations 
of tones as oscillations:
\[(n:0)\quad\hat{=}\quad ((\sqrt[12]{2})^n:1), \quad \text{ for } 0\le n\le 12 \text{ (one octave)}.\]

\noindent
In the next section \S
\ref{s:HauerTropen},
we present exact mathematical proofs
for symmetry properties and phases
of the \(44\) \textit{Tropen},
which J. M. Hauer
\cite{Hr1924,Hr1926,Hr1948}
developed as phrases
for the composition of twelve tone plays.
As in our previous article
\cite{BoMa2026},
we point out that the classification into \(44\) Tropen
is completely independent of symmetry properties,
however, fundamentally due to so-called \textit{wider-gleiche} orbits.


\section{Symmetries and phases of J. M. Hauer's \(44\) Tropen}
\label{s:HauerTropen}

\noindent
We briefly summarize the foundations
of twelve tone compositions.
See also
\cite[\S\ 3, pp. 3--7]{BoMa2026}.

\begin{definition}
\label{dfn:Reihe}
By a twelve tone series, briefly a \textit{series},
we understand an ordered dodecuplet
\(R=(R_1,\ldots,R_{12})\in Z^{12}\)
without repetitions
in the twelve tone space \(Z:=\lbrace 0,\ldots,11\rbrace\).
\end{definition}


\noindent
The characteristic idea of \textbf{J. M. Hauer} was to endow the series \(R=H\dot{\cup}K\) with a structure
by splitting it disjointly into a \textbf{half series} \(H\) and its \textbf{complement} \(K=R\setminus H\).

\begin{definition}
\label{dfn:Halbreihe}
By a twelve tone half series, briefly a \textit{half series},
we understand an ordered sextet
\(H=(H_1,\ldots,H_6)\in Z^6\)
without repetitions
in the twelve tone space \(Z=\lbrace 0,\ldots,11\rbrace\).
Such a half series \(H\) is called \textit{canonical},
if it is ordered strictly monotonically ascending, that is
\(H_1<H_2<\ldots<H_6\).
\end{definition}

\noindent
For each half series \(H\), its \textit{complement} \(K\),
which consists of \(Z\setminus\lbrace H_1,\ldots,H_6\rbrace\),
is determined uniquely and disjoint to \(H\).


We require yet another additional condition
for the optimal mathematical modeling
with a lexicographical order (Id.) of all orbits:

\begin{definition}
\label{dfn:Norm}
A \textit{normalization} of pairs of canonical half series
\((H,K)\in Z^6\times Z^6\) in the twelve tone space \(Z\) can be enforced
by the condition \(0\in H\), and thus \(0\not\in K\).
\end{definition}

\noindent
The pitch classes, taken with respect to the equally tempered scale,
together with the operation of addition modulo \(12\),
form a group \(G:=\lbrace 0,1,\ldots,11\rbrace\),
isomorphic to the cyclic group \(C_{12}\) of order \(12\),
which has the identifier \(\langle 12,2\rangle\) in the SmallGroups Database
\cite{BEO2002,BEO2005,GAP2014,MAGMA2026}.
In particular, \(G\) is an abelian (i.e. commutative) finite group.
The neutral element of the group \(G\) is \(0\).
A generator of order \(12\) is the element \(1\).

We let \(G\) operate
on the twelve tone space \(Z\) and
on the half series \(Z^6\)
by \textit{transpositions} (interval shifts),

\begin{equation}
\label{eqn:Transpositions}
T_n:\,Z\to Z,\quad x\mapsto T_n(x)\equiv x+n\,(\mathrm{mod}\,12),
\end{equation}

\noindent
which move a pitch class up by \(n\) semitones, for any fixed non-negative integer \(n\in G\),
and similarly shift all members of a half series simultaneously

\begin{equation}
\label{eqn:Action}
()^n:\,Z^6\to Z^6,\quad H=(H_1,\ldots,H_6)\mapsto H^n:=(T_n(H_1),\ldots,T_n(H_6)).
\end{equation}

\begin{definition}
\label{dfn:Orbit}
The \textit{orbit} of a half series
\(H\in Z^6\) in the twelve tone space \(Z\) 
under the group \(G\) of transpositions (interval shifts)
is the set of all movements of \(H\) up by \(n\) semitones,
\(H^G:=\lbrace H^n\mid n\in G\rbrace\).
\end{definition}


\begin{definition}
\label{dfn:Mirror}
The \textbf{mirror} \(M=(M_1,\ldots,M_6)\)
of a half series \(H=(H_1,\ldots,H_6)\)
is constructed by means of reflection
with respect to the tonic \(0\), that is,
\(M_i\equiv -H_i\,(\mathrm{mod}\,12)\),
for each \(1\le i\le 6\).
\end{definition}

\noindent
According to the behavior of the mirror \(M\)
of a half series \(H\)
with respect to the group operation by \(G\),
V. Sokolowsky, a student of J. M. Hauer,
introduced several \textbf{symmetry properties}.

\begin{definition}
\label{dfn:Symmetry}
A half series \(H\) with
complement \(K\) and
mirror \(M\) is called \\
\textbf{EXO}symmetric, if \(M^G\not\in\lbrace H^G,K^G\rbrace\), i.e., the mirror \(M\) neither belongs to \(H^G\) nor to \(K^G\), \\
\textbf{ENDO}symmetric, if \(M^G=H^G\ne K^G\), i.e., the mirror \(M\) belongs to \(H^G\) (but not to \(K^G\)), \\
\textbf{MONO}symmetric, if \(M^G=K^G\ne H^G\), i.e., the mirror \(M\) belongs to \(K^G\) (but not to \(H^G\)), \\
\textbf{POLY}symmetric, if \(M^G=H^G=K^G\), i.e., \(H\) is endo- and monosymmetric and wider-gleich.
\end{definition}


\noindent
In Table
\ref{tbl:LexTropen},
the \(44\) Tropen
\((H^G\cup K^G)\,(\mathrm{mod}\,G)\)
with a \textbf{new enumeration} \textbf{(Tr.)} are arranged in such a manner
that the representing half series \(H\) are
\textit{lexicographically ascending} and always \textit{normalized} by \(0\in H\).
Instead of the complement \(K\) of \(H\),
whose construction is straight forward,
we always give the normalized representative \(H(K)\) of the orbit \(K^G\).
With pairs of orbit identifiers (Id., Co.)
and the Hauer Tropen number \textbf{(No.)}
the correspondence to our article
\cite{BoMa2026}
and to J. M. Hauer's works
\cite{Hr1924,Hr1926,Hr1948,Sm1965}
is provided. 
Column Sym also counts the phases of \(H\) and \(K\).

\renewcommand{\arraystretch}{1.5}

\begin{table}[ht]
\caption{Symmetries of \(44\) Tropen with new and old identifiers Tr. and No.}
\label{tbl:LexTropen}
\begin{center}
\begin{tabular}{|r|r|c|c|r|r|c||r|r|c|c|r|r|c|}
\hline
    \textbf{Tr.} &    Id. & \(H\)      & \(H(K)\)   &    Co. &    \textbf{No.} & Sym      &    \textbf{Tr.} &    Id. & \(H\)      & \(H(K)\)   &    Co. &    \textbf{No.} & Sym      \\
\hline
  \(\mathbf{1}\) &  \(1\) & \(012345\) & \(012345\) &  \(1\) &  \(\mathbf{1}\) & 1POLY    & \(\mathbf{23}\) & \(32\) & \(012479\) & \(01356A\) & \(66\) & \(\mathbf{37}\) & 6EXO6,38 \\
  \(\mathbf{2}\) &  \(2\) & \(012346\) & \(01234A\) &  \(6\) &  \(\mathbf{2}\) & 2MONO6   & \(\mathbf{24}\) & \(33\) & \(01247A\) & \(01346A\) & \(58\) & \(\mathbf{32}\) & 6ENDO5   \\
  \(\mathbf{3}\) &  \(3\) & \(012347\) & \(01239A\) & \(21\) &  \(\mathbf{5}\) & 3EXO6,6  & \(\mathbf{25}\) & \(34\) & \(012489\) & \(01256A\) & \(40\) & \(\mathbf{27}\) & 6MONO6   \\
  \(\mathbf{4}\) &  \(4\) & \(012348\) & \(012456\) & \(22\) &  \(\mathbf{7}\) & 4ENDO4   & \(\mathbf{26}\) & \(38\) & \(012568\) & \(01267A\) & \(49\) & \(\mathbf{24}\) & 6EXO6,25 \\
  \(\mathbf{5}\) &  \(5\) & \(012349\) & \(012356\) &  \(7\) &  \(\mathbf{6}\) & 5EXO3,5  & \(\mathbf{27}\) & \(39\) & \(012569\) & \(013489\) & \(62\) & \(\mathbf{16}\) & 6EXO6,15 \\
  \(\mathbf{6}\) &  \(8\) & \(012357\) & \(01238A\) & \(20\) &  \(\mathbf{9}\) & 4MONO6   & \(\mathbf{28}\) & \(41\) & \(012578\) & \(012679\) & \(48\) & \(\mathbf{30}\) & 6MONO6   \\  
  \(\mathbf{7}\) &  \(9\) & \(012358\) & \(01279A\) & \(54\) & \(\mathbf{23}\) & 5EXO6,20 & \(\mathbf{29}\) & \(42\) & \(012579\) & \(013578\) & \(67\) & \(\mathbf{36}\) & 6ENDO6   \\
  \(\mathbf{8}\) & \(10\) & \(012359\) & \(01245A\) & \(26\) & \(\mathbf{19}\) & 6EXO5,21 & \(\mathbf{30}\) & \(43\) & \(01257A\) & \(013568\) & \(64\) & \(\mathbf{38}\) & 6EXO6,37 \\
  \(\mathbf{9}\) & \(11\) & \(01235A\) & \(01235A\) & \(11\) & \(\mathbf{10}\) & 6POLY    & \(\mathbf{31}\) & \(44\) & \(012589\) & \(013478\) & \(59\) & \(\mathbf{15}\) & 6EXO6,16 \\
 \(\mathbf{10}\) & \(12\) & \(012367\) & \(012389\) & \(19\) &  \(\mathbf{3}\) & 4MONO5   & \(\mathbf{32}\) & \(45\) & \(01258A\) & \(013468\) & \(56\) & \(\mathbf{33}\) & 6EXO6,31 \\
 \(\mathbf{11}\) & \(13\) & \(012368\) & \(01278A\) & \(53\) & \(\mathbf{18}\) & 5EXO6,22 & \(\mathbf{33}\) & \(46\) & \(01259A\) & \(01259A\) & \(46\) & \(\mathbf{28}\) & 6EXO,29  \\ 
 \(\mathbf{12}\) & \(14\) & \(012369\) & \(013467\) & \(55\) & \(\mathbf{14}\) & 6ENDO6   & \(\mathbf{34}\) & \(47\) & \(012678\) & \(012678\) & \(47\) &  \(\mathbf{4}\) & 4POLY    \\
 \(\mathbf{13}\) & \(15\) & \(01236A\) & \(01249A\) & \(36\) & \(\mathbf{21}\) & 6EXO6,19 & \(\mathbf{35}\) & \(57\) & \(013469\) & \(01347A\) & \(61\) & \(\mathbf{34}\) & 6MONO6   \\ 
 \(\mathbf{14}\) & \(16\) & \(012378\) & \(012567\) & \(37\) &  \(\mathbf{8}\) & 5ENDO5   & \(\mathbf{36}\) & \(60\) & \(013479\) & \(013569\) & \(65\) & \(\mathbf{35}\) & 6ENDO6   \\
 \(\mathbf{15}\) & \(17\) & \(012379\) & \(012467\) & \(27\) & \(\mathbf{22}\) & 6EXO5,18 & \(\mathbf{37}\) & \(68\) & \(013579\) & \(01468A\) & \(79\) & \(\mathbf{43}\) & 6MONO6   \\
 \(\mathbf{16}\) & \(18\) & \(01237A\) & \(012457\) & \(23\) & \(\mathbf{20}\) & 6EXO5,23 & \(\mathbf{38}\) & \(69\) & \(01357A\) & \(01368A\) & \(75\) & \(\mathbf{42}\) & 6MONO6   \\ 
 \(\mathbf{17}\) & \(24\) & \(012458\) & \(01269A\) & \(52\) & \(\mathbf{26}\) & 6MONO6   & \(\mathbf{39}\) & \(70\) & \(013589\) & \(01458A\) & \(77\) & \(\mathbf{13}\) & 6MONO6   \\
 \(\mathbf{18}\) & \(25\) & \(012459\) & \(012459\) & \(25\) & \(\mathbf{29}\) & 6EXO,28  & \(\mathbf{40}\) & \(71\) & \(01358A\) & \(01358A\) & \(71\) & \(\mathbf{41}\) & 6POLY    \\ 
 \(\mathbf{19}\) & \(28\) & \(012468\) & \(01268A\) & \(51\) & \(\mathbf{11}\) & 6MONO6   & \(\mathbf{41}\) & \(72\) & \(013679\) & \(01467A\) & \(78\) & \(\mathbf{39}\) & 6MONO6   \\
 \(\mathbf{20}\) & \(29\) & \(012469\) & \(01348A\) & \(63\) & \(\mathbf{31}\) & 6EXO6,33 & \(\mathbf{42}\) & \(73\) & \(01367A\) & \(013689\) & \(74\) & \(\mathbf{40}\) & 6ENDO6   \\
 \(\mathbf{21}\) & \(30\) & \(01246A\) & \(01248A\) & \(35\) & \(\mathbf{12}\) & 6MONO6   & \(\mathbf{43}\) & \(76\) & \(014589\) & \(014589\) & \(76\) & \(\mathbf{17}\) & 6POLY    \\
 \(\mathbf{22}\) & \(31\) & \(012478\) & \(012689\) & \(50\) & \(\mathbf{25}\) & 6EXO6,24 & \(\mathbf{44}\) & \(80\) & \(02468A\) & \(02468A\) & \(80\) & \(\mathbf{44}\) & 6POLY    \\
\hline
\end{tabular}
\end{center}
\end{table}


\begin{fundamental}
\label{thm:Fundamental}
By the construction of the mirror \(M\)
of the defining half series \(H\)
and forming the orbit \(M^G\) of \(M\) under
the operation of the additive cyclic group \(G=\mathbb{Z}/12\,\mathbb{Z}\)
of transpositions (interval shifts),
the totality of the \(44\) Tropen \(H^G\cup K^G\),
as double orbits of half series \(H\) and complements \(K\), 
splits into
\begin{enumerate}
\item
\(9\) pairs \((T_1,T_2)\) of EXOsymmetric Tropen \(T_1=(H_1^G,K_1^G)\), and the mirror \(T_2=(H_2^G,K_2^G)\): \\
\(\mathbf{(5,6),(15,16),(18,22),(19,21),(20,23),(24,25),(28,29),(31,33),(37,38)}\),
\item
\(7\) ENDOsymmetric Tropen: \(\mathbf{7,8,14,32,35,36,40}\),
\item
\(13\) MONOsymmetric Tropen: \(\mathbf{2,3,9,11,12,13,26,27,30,34,39,42,43}\),
\item
\(6\) POLYsymmetric Tropen: \(\mathbf{1,4,10,17,41,44}\),
\end{enumerate}
always with Hauer's enumeration \((\mathbf{No.})\) as in the Table
\ref{tbl:LexTropen}.
\end{fundamental}

\newpage

\begin{proof}
With the aid of a program script
for the Computational Algebra System Magma
\cite{MAGMA2026}
we generate a splitting of the \(924\)
monotonically ascending \(12\)-tone half series
\(H=(H_1,\ldots,H_6)\in Z^6=\lbrace 0,\ldots,11\rbrace^6\)
into \(80\) orbits
\[H^G:=\lbrace (H_1+n,\ldots,H_6+n)\,(\mathrm{mod}\,12)\mid n\in G\rbrace\]
under the additive cyclic group
\(G=\mathbb{Z}/12\,\mathbb{Z}\)
of \textit{transpositions} (interval shifts),
respectively pitch classes.
By classification and collecting the orbits
\(H^G\cup K^G\)
of half series \(H\) and its complement \(K\)
we obtain exactly the \(44\) \textit{Tropen}
by \textit{Josef Matthias Hauer},
completely independent of symmetry properties,
hovever, essentially due to so-called \textit{wider-gleiche} orbits.
Then we construct the mirror \(M\) of each orbit representative \(H\)
and test the orbit \(M^G\) for membership in some Trope,
using stored normalized canonical representatives
(see the Definitions
\ref{dfn:Halbreihe}
and
\ref{dfn:Norm})
of the \(80\) orbits.
According to Definition
\ref{dfn:Symmetry},
we obtain the statements above in the Fundamental Theorem
from the computational results mentioned.
The census is complete, since
\(9\cdot 2+7+13+6=44\)
is the total number of all Tropen.
\end{proof}

\begin{remark}
\label{rmk:Symmetry}
There is a unique pair of EXOsymmetric Tropen,
with \(\mathbf{(28,29)}\) as their Hauer identifiers \((\mathbf{No.})\),
which consists of wider-gleiche Tropen.
\end{remark}


\begin{definition}
\label{dfn:Phases}
Let \((H,K)\) be a pair, consisting of a half series \(H=(H_1,\ldots,H_6)\in Z^6\)
and its complement \(K=(K_1,\ldots,K_6)\in Z^6\) with elements \(Z\setminus\lbrace H_1,\ldots,H_6\rbrace\), 
form the series \(R=(R_1,\ldots,R_{12})\in Z^{12}\) with
\((R_1,\ldots,R_6)=(H_1,\ldots,H_6)\) and
\((R_7,\ldots,R_{12})=(K_1,\ldots,K_6)\) by concatenation,
and let \(\varphi_n(R)\) or
\(R^{(n)}:=(R_{1+n},\ldots,R_{12};R_1,\ldots,R_n)\)
be the cyclic permutation of \(R\), for each \(0\le n\le 11\).
\(R^{(n)}\) is called \textit{phase}-\(n\) (or \(n\)-th phase) of the series \(R\).
\end{definition}

\noindent
The components of phase-\(n\) of the series \(R\) can also be constructed by the rule
\begin{equation}
\label{eqn:Phases}
R^{(n)}_i:=
\begin{cases}
R_{i+n}& \text{ if } i+n\le 12, i.e., 1\le i\le 12-n, \\
R_{i+n-12}& \text{ if } i+n> 12, i.e., 12-n<i\le 12,
\end{cases}
\end{equation}
for each \(1\le i\le 12\).

\noindent
For instance, \\
phase-\(0\) is the series \(\varphi_0(R)=R^{(0)}=(R_1,\ldots,R_{12})\) itself, \\
phase-\(1\) is \(\varphi_1(R)=R^{(1)}=(R_2,\ldots,R_{12};R_1)\), and \\
phase-\(11\) is \(\varphi_{11}(R)=R^{(11)}=(R_{12};R_1,\ldots,R_{11})\). \\
Note that phase-\(12\), \(\varphi_{12}(R)=R^{(12)}=(R_1,\ldots,R_{12})\) would again be the series \(R\) itself.

\begin{theorem}
\label{thm:Phases}
For \(6\le n\le 11\),
the phase \(R^{(n)}\) defines the same Trope as \(R^{(n-6)}\). \\
Hence, the phases \(R^{(0)},\ldots,R^{(11)}\) of a series \(R\)
define at most six Tropen,
which are already given by the phases \(R^{(0)},\ldots,R^{(5)}\).
\end{theorem}

\begin{proof}
In the phase \(R^{(n)}=(K,H)\)
the complement \(K\) and the half series \(H\)
are just in the reverse order
as in the phase \(R^{(n-6)}=(H,K)\),
for \(6\le n\le 11\).
And \(H\), \(K\) generate the same Trope.
\end{proof}


\section{Interesting applications of Tropen}
\label{s:Applications}

\noindent
In our previous article
\cite[\S\ 5, p. 8]{BoMa2026},
we considered the chord in the first bar of \textit{Nomos}, op. 1, by J. M. Hauer
\cite[p. 3]{Hr1912}:
\begin{equation}
\label{eqn:HauerNomos1}
D_1 - B^\flat_1 - F - C^\flat - e^\flat - a^\flat,
\end{equation}
a superposition of
the \(B^\flat\) Major chord \(D_1\) -- \(B^\flat_1\) -- \(F\)
and the \(a^\flat\) minor chord \(C^\flat\) -- \(e^\flat\) -- \(a^\flat\),
which turned out to give rise to Hauer's \textbf{ENDOsymmetric} Trope \textbf{No.} \(\mathbf{40}\).
The same Trope arises
from the bars 30--31 of our own composition \textit{Foggy Autumn},
at the end of the \lq\lq Fantastico\rq\rq\ section.

Now we give further interesting applications
of Tropen theory
to concrete compositions for the equally tempered piano.

\begin{itemize}
\item
A compliant variant of the half series
\eqref{eqn:HauerNomos1}
was extended to an amenable full twelve tone series by ourselves 
\begin{equation}
\label{eqn:FullSeries}
c^\sharp - E_1 - C - G - g^\flat - a^\flat - e^\flat - c^\flat - B^{\flat\flat} - F - B^\flat_1 - D_1.
\end{equation}
It contains several chords,
the \(C\) Major \(c^\sharp\) -- \(E_1\) -- \(C\) -- \(G\) with positive suspension \(c^\sharp\),
the \(a^\flat\,7-\) minor \(g^\flat\) -- \(a^\flat\) -- \(e^\flat\) - \(c^\flat\),
the ambiguous \(F\,7-\,5-\) respectively \(B\,7-\,5-\) Major \(e^\flat\) -- \(c^\flat\) -- \(B^{\flat\flat}\) -- \(F\) with tritonus,
and the \(B^\flat\) Major \(B^{\flat\flat}\) -- \(F\) -- \(B^\flat_1\) -- \(D_1\) with negative suspension \(B^{\flat\flat}\).
The final six components \(e^\flat\) -- \(c^\flat\) -- \(B^{\flat\flat}\) -- \(F\) -- \(B^\flat_1\) -- \(D_1\)
form the half series \((620815)\) with respect to the tonic A,
respectively the normalized canonical half series \(H=(012568)\) with Id. \(38\) in Table
\ref{tbl:LexTropen}.
This half series uniquely determines Hauer's Trope \textbf{No.} \(\mathbf{24}\).
The complement \(K=(3479AB)\) is an element of the orbit with
normalized canonical representative \(H(K)=(01267A)\) and identifier Co. \(49\).
The Trope is \textbf{EXOsymmetric} with mirror Trope \textbf{No.} \(\mathbf{25}\).
\item
In the bars 130--131 of the \textit{Fifth Sonata}, op. 53, by A. N. Skryabin
\cite[p. 98]{Sk1907},
we have the sequence
\begin{equation}
\label{eqn:Skryabin}
b^\flat - b - c_1 - f^\sharp_1 - a^\flat - d,
\end{equation}
which defines a half series \((1239B5)\)
respectively canonical half series \((12359B)\).
According to Table
\ref{tbl:LexTropen},
a half tone (small second) shift down yields the normalized canonical representative
\(H(K)=(01248A)\) of the complement Co. 35 in
Hauer's \textbf{MONOsymmetric} Trope \textbf{No.} \(\mathbf{12}\)
with half series \(H=(01246A)\), Id. 30.
\item
Bar 21 in our own composition \textit{Foggy Autumn},
at the end of the \lq\lq Splendido\rq\rq\ section,
contains the sequence
\begin{equation}
\label{eqn:FoggyAutumn}
g - g^\sharp - b - c^\sharp_1 - f^\sharp_1 - d^\sharp_1,
\end{equation}
which is the half series \((AB2496)\), respectively canonical half series \((2469AB)\).
In Table
\ref{tbl:LexTropen},
it is represented by \(H=(012579)\) with Id. 42 and \(H(K)=(013578)\) with Co. 67,
that is Hauer's \textbf{ENDOsymmetric} Trope \textbf{No.} \(\mathbf{36}\).
\item
Bar 25 of \textit{Play Piano Play}, No. 10, \textit{Pacific Ocean}, by F. Gulda
\cite[p. 45]{Gu1971}
contains the chord \(f\,9-\,7+\,4\),
\begin{equation}
\label{eqn:GuldaPacific}
G^\flat - d^\flat - e - a^\flat - b^\flat - c_1,
\end{equation}
which is the half series \((947B13)\), respectively canonical half series \((13479B)\).
In Table
\ref{tbl:LexTropen},
it is represented by the normalized complement \(H(K)=(01468A)\) with Co. 79,
that is, Hauer's \textbf{MONOsymmetric Trope} \textbf{No.} \(\mathbf{43}\)
with half series \((013579)\) Id. 68.
Similarly, bar 27 contains the chord \(b^\flat\,9-\,7+\,4\),
shifted up by a quart \((+5)\).
The same Trope arises from Skryabin's prometheic quart chord
\(C\) -- \(F^\sharp\) -- \(B^\flat\) -- \(e\) -- \(a\) -- \(d_1\).
\end{itemize}


\section{Acknowledgements}
\label{s:Thanks}

The authors would like to express their gratitude to Herrn
\textit{em. o. Univ.-Prof. Gerhard Zeller},
head of the NOMOS Bildungs- und Forschungs-Institut
f\"ur ganzheitlich-harmonikale Strukturformen
Zahl-Farbe-Klang im Werk von Hans Florey,
Frau \textit{Univ.-Prof. Annemarie Zeller},
and Frau 
\textit{Dr. Erica Bisesi}
from the Center of Systematic Music Theory,
both at the University of Music and Arts in Graz, Austria,
for stimulating our interest in studying the
connections between musical expression
and mathematical structures.

The second author gratefully acknowledges that his research is supported by
the Austrian Science Fund (FWF): projects J0497-PHY, P26008-N25,
and by the Research Executive Agency of the European Union (EUREA):
project Horizon Europe 2021--2027.


\section{Data availability}
\label{s:Data}

\noindent
Magma program scripts and output
may be requested from the second author via email.


\section{Conflict of interests}
\label{s:Conflict}

\noindent
The authors declare that no conflict of interests arises from this article.



\end{document}